\documentclass[12pt,a4paper]{article}
\ifdefined\XeTeXversion
  \IfFileExists{ctex.sty}{\usepackage[scheme=plain]{ctex}}{}
\fi
\ifdefined\XeTeXversion\else
  \usepackage[T1]{fontenc}
  \usepackage{lmodern}
\fi
\usepackage{amsmath,amsfonts,amssymb,amsthm}

\title{A proof of the H\"{a}ggkvist--Jackson conjecture on long cycles}
\author{%
  Weihua He$^{a}$\qquad Xia Li$^{b}$\qquad
  Weihua Yang$^{c}$\thanks{Corresponding author: Weihua Yang
  (\texttt{yangweihua@tyut.edu.cn}).}\\[8pt]
  \normalfont\footnotesize $^{a}$\,Guangdong University of Technology, China\quad
  \texttt{hwh12@gdut.edu.cn}\\
  \normalfont\footnotesize $^{b}$\,Taiyuan Normal University, China\quad
  \texttt{lxycy614@163.com}\\
  \normalfont\footnotesize $^{c}$\,Taiyuan University of Technology, China\quad
  \texttt{yangweihua@tyut.edu.cn}%
}
\date{}
\makeatletter
\renewcommand{\@maketitle}{%
  \begingroup\centering
    {\linespread{1.08}\LARGE\bfseries\@title\par}
    \vspace{15pt}
    {\linespread{1.06}\large\bfseries
      \begin{tabular}{@{}c@{}}\@author\end{tabular}\par}
  \endgroup
  \vspace{10pt}}

\renewcommand{\@seccntformat}[1]{\csname the#1\endcsname.\enspace}
\renewcommand{\section}{\@startsection{section}{1}{0pt}%
  {-19pt plus -4pt minus -2pt}{10pt plus 2pt minus 2pt}%
  {\normalfont\normalsize\bfseries}}
\renewcommand{\subsection}{\@startsection{subsection}{2}{0pt}%
  {-15pt plus -3pt minus -2pt}{8pt plus 2pt minus 2pt}%
  {\normalfont\normalsize\itshape}}

\long\def\@makecaption#1#2{%
  \vskip\abovecaptionskip
  \begingroup\small
  \sbox\@tempboxa{#1. #2}%
  \ifdim\wd\@tempboxa>\hsize
    \noindent #1. #2\par
  \else
    \hbox to\hsize{\hfil\box\@tempboxa\hfil}%
  \fi\endgroup
  \vskip\belowcaptionskip}
\makeatother

\newtheoremstyle{journal}{11pt plus 3pt minus 2pt}{10pt plus 2pt minus 2pt}%
  {\itshape}{}{\bfseries}{.}{.5em}{}
\theoremstyle{journal}
\newtheorem{lem}{Lemma}[section]
\newtheorem{thm}[lem]{Theorem}
\newtheorem{cor}[lem]{Corollary}
\newtheorem{known}{Theorem}

\numberwithin{equation}{section}
\renewenvironment{proof}[1][\proofname]{%
  \par\pushQED{\qed}\normalfont
  \topsep=10pt plus 2pt minus 2pt\relax
  \trivlist\item[\hskip\labelsep\bfseries #1.]\ignorespaces
}{\popQED\endtrivlist}

\begin{document}
\maketitle
\setlength{\abovedisplayskip}{11pt plus 2pt minus 3pt}
\setlength{\belowdisplayskip}{11pt plus 2pt minus 3pt}
\setlength{\abovedisplayshortskip}{5pt plus 2pt}
\setlength{\belowdisplayshortskip}{7pt plus 2pt minus 2pt}

\begin{abstract}
In 1985, H\"aggkvist and Jackson proposed a strengthening
of Woodall's conjecture on long cycles in 2-connected graphs.
We prove their conjecture that every 2-connected graph of
order $n$ with at least $\max\{2k-1,(n+k+2)/2\}$ vertices
of degree at least $k$ contains a cycle of length at least
$\min\{n,2k\}$.
\end{abstract}

\section{Introduction}\label{intro}
All graphs in this paper are finite and simple. For a graph $G$ of order $n$,
let $d_G(v)$ denote the degree of $v$, $\delta(G)$ the minimum degree of $G$,
and $c(G)$ its circumference, that is, the length of a longest cycle in $G$. For a positive integer
$k$, put
\[
 B_k(G)=\{v\in V(G):d_G(v)\geqslant k\},\qquad h_k(G)=|B_k(G)|.
\]
We consider lower bounds on $h_k(G)$ that guarantee a cycle of length
at least $2k$ in a $2$-connected graph of order $n\geqslant2k$.

\begin{known}[Dirac~\cite{Dirac} and Bondy~\cite{Bondy}]\label{dirac}
Let $G$ be a $2$-connected graph of order $n$.
Then $c(G)\geqslant\min\{n,2\delta(G)\}$.
More generally, if $h_k(G)\geqslant n-1$, then $c(G)\geqslant\min\{n,2k\}$.
\end{known}

Bondy's extension of Dirac's theorem allows one vertex of degree less than
$k$. In 1975, Woodall~\cite{Woodall} conjectured that, for $n\geqslant2k$,
one may allow up to $\lfloor n/2\rfloor-k$ such vertices. This conjecture
appears as Problem~7 in Appendix~IV of Bondy and Murty~\cite{BM}.

In 1985, H\"aggkvist and Jackson~\cite{HJ} obtained the following partial
results. In Theorems~\ref{oldhj}--\ref{veld}, $G$ is a $2$-connected graph
of order $n$ and $k\geqslant2$.

\begin{known}[H\"{a}ggkvist and Jackson~\cite{HJ}]\label{oldhj}
We have $c(G)\geqslant2k$ if either of the following holds.
\begin{enumerate}
\setlength{\itemsep}{4pt}\setlength{\parsep}{0pt}\setlength{\topsep}{5pt}
\item[(i)] $n\leqslant3k-2$ and $h_k(G)\geqslant2k$.
\item[(ii)] $n\geqslant3k-2$ and $h_k(G)\geqslant n-(k-1)/2$.
\end{enumerate}
\end{known}

H\"aggkvist and Li~\cite{HL2002} proved Woodall's conjecture for
$3$-connected graphs with $k\geqslant25$. In 2002, Hao Li~\cite{Li02} used $(k,B)$-connectivity and vines on paths to show
that $h_k(G)\geqslant n/2+k$ implies $c(G)\geqslant2k-13$ for $2$-connected graphs. Li also
noted that he had given a proof for $k\geqslant683$ in an earlier
report~\cite{Li01}. In 2021, Li and
Ning~\cite{LN} proved the conjecture by strengthening a theorem
of Erd\H{o}s and Gallai~\cite{EG} on paths with prescribed ends.

\begin{known}[Li and Ning~\cite{LN}]\label{woodall}
If $h_k(G)\geqslant n/2+k$, then $c(G)\geqslant2k$.
\end{known}

Let $C$ be a longest cycle of $G$. Li and Ning~\cite[Theorem~2.1 and
Lemma~2.1]{LN} showed that $c(G)\geqslant2k$ if more than half the vertices
of some component of $G-V(C)$ belong to $B_k(G)$
(see also Corollary~\ref{majority}). Under Woodall's hypothesis,
$2h_k(G)-n\geqslant2k$. If $|V(C)|<2k$, then more than half the vertices
outside $C$ belong to $B_k(G)$, so such a component exists.

We prove the following conjecture of H\"aggkvist and Jackson~\cite{HJ},
posed in 1985 as a strengthening of Woodall's conjecture
(see also~\cite[Conjecture~3]{LN}).

\begin{thm}\label{main}
Let $G$ be a $2$-connected graph of order $n$ and $k$ a positive integer. If
\[
 h_k(G)\geqslant\max\left\{2k-1,\frac{n+k+2}{2}\right\},
\]
then $c(G)\geqslant\min\{n,2k\}$.
\end{thm}

For $2k\leqslant n\leqslant3k-4$, Theorem~\ref{main} lowers the bound
on $h_k(G)$ in Theorem~\ref{oldhj}(i) from $2k$ to $2k-1$.
For $k\geqslant4$ and $n\geqslant3k-4$, it lowers Woodall's bound
from $(n+2k)/2$ to $(n+k+2)/2$.

One may also ask how many vertices of $B_k(G)$ lie on a common cycle.
Shi~\cite{Shi} proved that every $2$-connected graph of order $n$ has a
cycle containing all vertices of degree at least $n/2$.
Veldman generalised this result as follows.

\begin{known}[Veldman~\cite{Veldman}]\label{veld}
Some cycle $C$ satisfies
\[
 |B_k(G)\setminus V(C)|\leqslant\max\{0,n-2k\}.
\]
Moreover, if $n\leqslant3k-2$, there is a cycle $C$ such that either
$B_k(G)\subseteq V(C)$ or $|V(C)|\geqslant2k$.
\end{known}

The second assertion of Theorem~\ref{veld} implies Theorem~\ref{oldhj}(i),
which also follows from a result of Li, Li and Yang~\cite{LLY} on cycles
through prescribed vertex sets.

Hao Li~\cite[Conjecture~4.14]{Li} conjectured that $h_k(G)\geqslant(n+k)/2$
suffices for $c(G)\geqslant2k$ when $G$ is $2$-connected and
$n\geqslant2k$. As Li and Ning~\cite{LN} observed, the examples of
H\"aggkvist and Jackson~\cite{HJ} disprove this conjecture.
For $n\geqslant3k-4$ and $k\geqslant4$, increasing Li's bound by one
suffices.

\begin{cor}\label{cor}
Let $k\geqslant4$ and $n\geqslant3k-4$.
If a $2$-connected graph $G$ of order $n$ satisfies $h_k(G)\geqslant(n+k)/2+1$, then
$c(G)\geqslant2k$.
\end{cor}
\begin{proof}
Since $n\geqslant3k-4\geqslant2k$ and $(n+k)/2+1\geqslant2k-1$,
the result follows from Theorem~\ref{main}.
\end{proof}

The following two examples of H\"aggkvist and Jackson~\cite{HJ}
(see also~\cite{LN}) show that neither term in the bound of
Theorem~\ref{main} can be decreased in general.

Let $k\geqslant6$ and $2k\leqslant n\leqslant3k-6$. Fix distinct
vertices $x,y$ of $K_{2k-2}$ and add $n-2k+2$ vertices, each with
neighbourhood $\{x,y\}$. The resulting graph $G$ is $2$-connected and
\[
    h_k(G)=2k-2.
\]
The graph $G-\{x,y\}$ consists of $K_{2k-4}$ and $n-2k+2$ isolated
vertices. A cycle of $G$ meets at most two of these components, so
\[
    c(G)\leqslant 2+(2k-4)+1=2k-1.
\]
For equality, take a Hamilton cycle of $K_{2k-2}$ containing $xy$ and
replace $xy$ by a path of length two through a new vertex. Since
$(n+k+2)/2\leqslant2k-2$, the first term in Theorem~\ref{main} cannot
be reduced to $2k-2$.

Now let $k\geqslant5$ be odd, let $t\geqslant2$ be an integer and put
$r=(k-1)/2$. Fix distinct vertices $x,y$ of $K_{k+1}$. For
$i=1,\ldots,t$, add a clique $A_i$ and an independent set $B_i$, each
of order $r$, all disjoint from one another and from $K_{k+1}$. Join
each vertex of $A_i$ to every vertex of $B_i\cup\{x,y\}$ and add no
other edges. Since $r\geqslant2$, the resulting graph $G$ is
$2$-connected. The vertices of $K_{k+1}$ have degree at least $k$,
those of $A_i$ have degree $2r+1=k$, and those of $B_i$ have degree $r$.
Thus
\[
    n=k+1+t(k-1),\qquad
    h_k(G)=k+1+tr=\frac{n+k+1}{2}.
\]

Let $P$ be an $x$--$y$ path of length at least two with all internal
vertices in $A_i\cup B_i$ for some $i$. Its first and last internal
vertices lie in $A_i$. Since $B_i$ is independent,
\[
    |V(P)\cap B_i|\leqslant |V(P)\cap A_i|-1.
\]
Thus
\[
    |V(P)\setminus\{x,y\}|
    \leqslant 2r-1=k-2.
\]
A cycle meeting two components of $G-\{x,y\}$ consists of two internally
disjoint $x$--$y$ paths. At most one has its internal vertices in
$K_{k+1}$, in which case it has at most $k-1$ such vertices. A cycle
meeting only one component has length at most $k+1$. Hence
\[
    c(G)\leqslant 2+(k-1)+(k-2)=2k-1.
\]
A Hamilton $x$--$y$ path in $K_{k+1}$ together with an $x$--$y$ path
whose internal vertices alternate between all $r$ vertices of $A_1$
and $r-1$ vertices of $B_1$ gives equality. Since
\[
    h_k(G)=\frac{n+k+1}{2}
    =\left\lceil\frac{n+k+2}{2}\right\rceil-1,
\]
the second term is sharp for each odd $k\geqslant5$ and infinitely many
values of $n$.

Under the hypothesis of Theorem~\ref{main}, the inequality
$2h_k(G)-n\geqslant k+2$ alone no longer suffices for the argument
following Theorem~\ref{woodall}. In Section~\ref{paths} we extend the
path and fan bounds of Li and Ning to sets in which at most half
the vertices have degree at least $k$. We then choose a longest cycle
$C$ among those meeting $V(G)\setminus B_k(G)$. For a suitable component
$D$ of $G-V(C)$, Lemma~\ref{partition} gives a partition of $N_C(D)$
such that vertices in distinct parts are joined by long paths through
$D$. In Section~\ref{finish} we use these paths to bound the degrees
on $C$ of certain vertices in $B_k(G)$.

\section{Paths, fans and endpoint degrees}\label{paths}
We follow Bondy and Murty~\cite{BM} for terminology. For distinct
vertices $x,y$ of a graph $F$, let $F+xy$ denote the graph obtained
by adding $xy$ if it is absent. We write $\ell(P)$ for the length of
a path $P$ and $P[x,y]$ for its subpath with ends $x,y$.

For $U,A\subseteq V(G)$, let $N(U)=(\bigcup_{u\in U}N_G(u))\setminus U$
and $N_A(U)=N(U)\cap A$. Write $N_A(v)=N_A(\{v\})$ and
$d_A(v)=|N_A(v)|$. We often identify a subgraph $J$ with its vertex
set, writing $G-J$ for $G-V(J)$ and $N_J(U)$ for $N_{V(J)}(U)$.
In particular, $d_C(v)$ counts all neighbours of $v$ on a cycle $C$,
including those joined to $v$ by chords. A path \emph{through} $U$ has
both ends outside $U$ and at least one internal vertex, with all its
internal vertices in $U$.

Put $H=B_k(G)$ and $L=V(G)\setminus H$. We call the vertices in $H$
\emph{high} and those in $L$ \emph{low}, always with respect to their
degrees in $G$. For $X\subseteq V(G)$, define its \emph{weight} and
\emph{deficit} by
\[
 w(X)=|X\cap H|-|X\cap L|,\qquad
 \operatorname{def}(X)=-w(X).
\]
For a subgraph $F$ we write $w(F)=w(V(F))$ and
$\operatorname{def}(F)=\operatorname{def}(V(F))$.

Erd\H{o}s and Gallai~\cite{EG} proved that a $2$-connected graph $F$
contains an $x$--$y$ path of length at least $r$ if every vertex other
than the distinct vertices $x,y$ has degree at least $r$.
Li and Ning obtained the following strengthening.

\begin{known}[B.~Li and Ning~\cite{LN}]\label{LNpath}
Let $x,y$ be distinct vertices of a $2$-connected graph $F$ of order $N$.
If at least $(N-1)/2$ vertices of $V(F)\setminus\{x,y\}$ have degree at least $r$ in
$F$, then $F$ contains an $x$--$y$ path of length at least $r$.
\end{known}

In the next lemma the vertices of degree at least $r$ need not form
a majority. We may also leave some of them undesignated, as we shall
do in the proof of Lemma~\ref{block}.

\begin{lem}\label{path}
Let $x,y$ be distinct vertices of a $2$-connected graph $F$. Among the
vertices of $V(F)\setminus\{x,y\}$, designate $a\geqslant1$ vertices of
degree at least $r$ in $F$ and leave $b$ undesignated.
Then $F$ contains an $x$--$y$ path of length at least $r-\max\{0,b-a+1\}$.
\end{lem}
\begin{proof}
If $a>b$, the result follows from Theorem~\ref{LNpath}. We may also
assume that the required length exceeds two, since $x$ and $y$ lie
on a common cycle.

Suppose $b\geqslant a$. We successively contract $b-a+1$ edges,
each time removing one undesignated vertex other than $x,y$.
Before the last contraction the graph has $2a+2\geqslant4$ vertices.

Let $F'$ be the current graph and choose an undesignated vertex
$v\notin\{x,y\}$. We claim that $v$ has a neighbour $u$ such that
$F'-\{u,v\}$ is connected. If $F'-v$ is $2$-connected, any neighbour
will do. Otherwise let $J$ be an end block of $F'-v$ and let $z$ be
the cut vertex of $F'-v$ in $J$. Since $F'-z$ is connected, $v$ has
a neighbour $u\in V(J)\setminus\{z\}$. Such a vertex $u$ is not a
cut vertex of $F'-v$, even if $J$ consists of a single edge.

Contract $uv$, keeping the label and status of $u$, and suppress loops and parallel
edges.
Deleting the merged vertex leaves a connected graph, and deleting any other vertex
gives a contraction of a connected graph.
At least three vertices remain, so the contraction preserves $2$-connectivity.

Each designated vertex loses at most one neighbour. Indeed, a vertex
other than $u$ loses a neighbour only if it is adjacent to both $u$
and $v$, and $u$ retains all its neighbours except $v$. After the
contractions, $a$ designated and $a-1$ undesignated vertices remain
apart from $x,y$. Theorem~\ref{LNpath} gives an $x$--$y$ path of
length at least $r-(b-a+1)$.

Undo the contractions in reverse order. If the path uses the contracted
vertex internally, its two incident edges lift to edges at $u$ or $v$.
Insert $uv$ precisely when they lift to different ends. If the
contracted vertex is $x$ or $y$, use $uv$ when necessary to restore
the prescribed end. Each step preserves simplicity and does not
decrease the length of the path.
\end{proof}

A \emph{fan} with centre $v\notin A$ and ends in $A$ is a family of
paths from $v$ to distinct vertices of $A$, pairwise disjoint except
at $v$, with no internal vertices in $A$. We call these paths the
\emph{arms} of the fan. The number of edges in the fan is the sum of
the lengths of its arms.

\begin{lem}\label{fan}
Let $G$ be $2$-connected, let $A\subseteq V(G)$ with $|A|\geqslant2$,
and let $U$ be a component of $G-A$ meeting $H$. Then there is a fan
with centre in $U$, at least two ends in $A$ and all other vertices
in $U$, having at least $k-\max\{0,1+\operatorname{def}(U)\}$ edges.
\end{lem}
\begin{proof}
We adapt the construction of Li and Ning~\cite[Theorem~2.1]{LN}.
Put $t=\max_{v\in U}d_A(v)$.
Since $G$ is $2$-connected and $|A|\geqslant2$, we have
$|N_A(U)|\geqslant2$.
Add two adjacent vertices $x,y$ to $G[U]$.
If $t=1$, fix $a\in N_A(U)$. Join $x$ to every vertex in $N_U(a)$ and
$y$ to every vertex of $U$ with a neighbour in $A\setminus\{a\}$.
If $t\geqslant2$, join $x$ to all vertices $u\in U$ with $d_A(u)=t$
and $y$ to all vertices $u\in U$ with $d_A(u)>0$.

The resulting graph is $2$-connected. Indeed, both $x$ and $y$ have
neighbours in $U$. For each $u\in U$, every component of $G[U]-u$
has a neighbour in $A$ since $G-u$ is connected. Hence each such
component has a neighbour in $\{x,y\}$ in the new graph.

If $t=1$, every vertex of $U$ retains its degree. If $t\geqslant2$,
a vertex with $t$ neighbours in $A$ gains two neighbours in
$\{x,y\}$, and one with between $1$ and $t-1$ neighbours in $A$
gains one. Thus every vertex of $U\cap H$ has degree at least
$k-\max\{0,t-2\}$ in the new graph. Designating these vertices in
Lemma~\ref{path}, we obtain an $x$--$y$ path of length at least
\[
 k-\max\{0,t-2\}-\max\{0,1+\operatorname{def}(U)\}.
\]
Take a longest such path and let $u_1,u_2$ be its first and last
internal vertices. If $t=1$, replace $x$ by $a$ and $y$ by a neighbour
of $u_2$ in $A\setminus\{a\}$. If $t\geqslant2$, first replace $y$ by
a neighbour of $u_2$ in $A$, then replace $x$ by a different vertex
of $N_A(u_1)$. This is possible since $d_A(u_1)=t$.

The two subpaths from $u_1$ to the new ends form a fan. For
$t\geqslant2$, add $t-2$ edges from $u_1$ to distinct vertices of
$N_A(u_1)$ other than the two ends. The resulting fan has the required
number of edges, also when $u_1=u_2$.
\end{proof}

\begin{lem}\label{offpath}
Let $G$ be $2$-connected with $c(G)<2k$ and let $G'$ be an induced
subgraph of $G$. For distinct $x,y\in V(G')$, let $P$ be a longest
$x$--$y$ path in $G'$. If a component $U$ of $G'-V(P)$ has no
neighbour outside $G'$, then $w(U)\leqslant0$.
\end{lem}
\begin{proof}
Since $U$ has no neighbour outside $G'$, it is a component of $G-V(P)$.
If $w(U)>0$, Lemma~\ref{fan} with $A=V(P)$ gives a fan with centre in
$U$ and at least $k$ edges. Let $z_1,\ldots,z_j$ be its ends in order
along $P$ and $p_1,\ldots,p_j$ the corresponding arm lengths.
Replacing $P[z_i,z_{i+1}]$ by the two corresponding arms gives an
$x$--$y$ path in $G'$. By the choice of $P$,
$\ell(P[z_i,z_{i+1}])\geqslant p_i+p_{i+1}$. Thus $P[z_1,z_j]$
and the first and last arms form a cycle of length at least
\[
 p_1+\sum_{i=1}^{j-1}(p_i+p_{i+1})+p_j=2\sum_{i=1}^j p_i\geqslant2k.
\]
This contradicts $c(G)<2k$.
\end{proof}

\begin{cor}[B.~Li and Ning~\cite{LN}]\label{majority}
Let $C$ be a longest cycle of a $2$-connected graph $G$.
If some component $U$ of $G-V(C)$ has $w(U)>0$, then $c(G)\geqslant2k$.
\end{cor}
\begin{proof}
Suppose $c(G)<2k$ and let $xy\in E(C)$. Since $C-xy$ is a longest
$x$--$y$ path in $G$, Lemma~\ref{offpath} with $G'=G$ gives
$w(U)\leqslant0$, a contradiction.
\end{proof}

\begin{lem}\label{endcount}
Let $P$ be a $u$--$v$ path of length at least two in a graph $G$, and suppose that
no cycle in $G$ has vertex set $V(P)$.
Let $Z$ be the union of a nonempty initial segment and a nonempty terminal segment
of $P$, with disjoint vertex sets.
Then
\[
 d_Z(u)+d_Z(v)\leqslant |Z|.
\]
If one segment contains $r\geqslant1$ consecutive vertices adjacent to neither $u$
nor $v$, then $d_Z(u)+d_Z(v)\leqslant |Z|-(r-1)$.
\end{lem}
\begin{proof}
Write the initial segment as $z_1,\ldots,z_p$, where $z_1=u$.
For $1\leqslant i<p$, at most one of $vz_i$ and $uz_{i+1}$ is an
edge. Otherwise, deleting $z_iz_{i+1}$ from $P$ and adding these two
edges gives a cycle on $V(P)$. These $p-1$ pairs account for all
contributions of the initial segment to $d_Z(u)+d_Z(v)$ except
possibly $vz_p$. The segment therefore contributes at most $p$.
The same argument applies to the terminal segment, with $u$ and $v$
interchanged.

For each of the $r-1$ pairs of consecutive vertices in the given
interval, both corresponding edges are absent. This reduces the bound
by $r-1$.
\end{proof}

\section{An extremal cycle and its attachments}\label{structure}
Suppose that $G$ is a counterexample to Theorem~\ref{main}. Clearly
$k\geqslant2$. If $n<2k$, then $n=2k-1$ and every vertex is high,
contrary to Dirac's theorem. Thus $n\geqslant2k$. Put $M=2k-1$. Then
\begin{equation}\label{budget}
 c(G)\leqslant M,\qquad |H|\geqslant M,\qquad w(G)=2h_k(G)-n\geqslant k+2.
\end{equation}

\subsection{Separating pairs and the choice of the cycle}
\begin{lem}\label{cut}
For any distinct $x,y\in V(G)$, at most one component of $G-\{x,y\}$ meets $H$.
\end{lem}
\begin{proof}
For each component $U$ of $G-\{x,y\}$, put $F_U=G[U\cup\{x,y\}]+xy$.
Since $G$ is $2$-connected, $N(U)=\{x,y\}$ and, for every $u\in U$,
each component of $G[U]-u$ has a neighbour in $\{x,y\}$. Hence $F_U$
is $2$-connected. Every vertex of $U$ has the same degree in $F_U$
as in $G$. If two components had positive weight, Lemma~\ref{path}
would give an $x$--$y$ path of length at least $k$ through each of
them. Neither path uses $xy$ as $k\geqslant2$, so their union would
be a cycle of length at least $2k$ in $G$.

Thus if two components meet $H$, one of them, say $D$, has
$d=\operatorname{def}(D)\geqslant0$.
A longest $x$--$y$ path through $D$ has length at least $\max\{2,k-d-1\}$ by
Lemma~\ref{path}.
The other component gives an $x$--$y$ path in $G-D$. Let $P$ be a
longest $x$--$y$ path in $G-D$. Since $N(D)=\{x,y\}$, no component
$U$ of $G-D-V(P)$ has a neighbour in $D$. By Lemma~\ref{offpath}
with $G'=G-D$, we have $w(U)\leqslant0$ for each such $U$. Hence
\[
 |V(P)|\geqslant w(P)=w(G)+d-\sum_U w(U)\geqslant k+2+d.
\]
It follows that $\ell(P)\geqslant k+1+d$. Together with the path
through $D$, this gives a cycle of length at least
$(k+1+d)+(k-d-1)=2k$, contrary to~\eqref{budget}.
\end{proof}

By Theorem~\ref{dirac}, $L\ne\varnothing$. Since every vertex of a
$2$-connected graph lies on a cycle, we may choose a longest cycle
$C$ among those meeting $L$.
Write $m=|V(C)|$, $\eta=M-m$ and $q=|V(C)\cap L|$.
Let $D_1,\ldots,D_t$ be the components of $G-V(C)$ and let
$d_i=\operatorname{def}(D_i)$.
Fix an edge $e$ of $C$ incident with a low vertex.
A longer path than $C-e$ between the ends of $e$ would give, together
with $e$, a longer cycle meeting $L$. Thus Lemma~\ref{offpath} applied
to $C-e$ gives $d_i\geqslant0$ for all $i$. In particular,
\[
 w(C)=w(G)-\sum_{i=1}^t w(D_i)
      =w(G)+\sum_{i=1}^t d_i\geqslant k+2.
\]
Since $w(C)=m-2q=M-\eta-2q$, it follows from~\eqref{budget} that
\begin{equation}\label{total}
 d_i\geqslant0,\qquad \eta+2q+\sum_i d_i\leqslant k-3,\qquad q\geqslant1.
\end{equation}
In particular $k-3\geqslant2q\geqslant2$, so $k\geqslant5$.
Also $|V(C)\cap H|=m-q\leqslant M-1<|H|$, so some component of $G-C$
contains a high vertex.
For any such component $D$, put $d=\operatorname{def}(D)$ and
\[
 S=N_C(D)=\{x\in V(C):N_G(x)\cap V(D)\ne\varnothing\},\qquad s=|S|.
\]
We call the vertices of $S$ the \emph{attachments} of $D$ on $C$.
By $2$-connectivity, $s\geqslant2$. If $s=2$, then $D$ is a component
of $G-S$ and $C-S$ contains a high vertex, since $|V(C)\cap H|\geqslant
w(C)\geqslant k+2$. This contradicts Lemma~\ref{cut}. Hence $s\geqslant3$.

The cycle $C$ need not be a longest cycle of $G$. Assign length $1+\eta$
to $e$ and length one to every other edge of $C$. We call the resulting
length of an arc its \emph{adjusted length}.
For $x,y\in S$ distinct, let $Q$ be any $x$--$y$ path through $D$.
Each $x$--$y$ arc $J$ of $C$ has adjusted length at least $\ell(Q)$.
If $e\notin E(J)$, replacing $J$ by $Q$ leaves $e$ on the cycle, so
$\ell(Q)\leqslant\ell(J)$.
If $e\in E(J)$, the resulting cycle has length at most $M$, so
$\ell(Q)\leqslant\ell(J)+\eta$.
The arcs between consecutive vertices of $S$ on $C$ are the \emph{gaps}
of $D$. Their adjusted lengths sum to $M$. Each has actual length at
least two, since replacing a single edge by a path through $D$ would
give a longer cycle containing every vertex of $C$.

\begin{lem}\label{tree}
Every tree with all leaves on $C$ and all internal vertices in $D$ has at most $k-1$
edges.
Moreover,
\begin{equation}\label{size}
 3\leqslant s\leqslant k-2.
\end{equation}
\end{lem}
\begin{proof}
Let $T$ be such a tree. We may assume that $T$ has at least two edges.
Let $x_1,\ldots,x_p$ be its leaves in cyclic order on $C$ and put
$x_{p+1}=x_1$. The $x_i$ all belong to $S$, and the path in $T$ from
$x_i$ to $x_{i+1}$ goes through $D$. Its length is therefore at most
the adjusted length of the corresponding arc. Each edge of $T$
separates the leaves into two nonempty sets, so at least two of these
paths contain it. Hence
\[
 2|E(T)|\leqslant\sum_{i=1}^{p}\operatorname{dist}_T(x_i,x_{i+1})
          \leqslant M=2k-1,
\]
and so $|E(T)|\leqslant k-1$.

Since $D$ meets $H$ and $d\geqslant0$, it also meets $L$. Thus
$|D|\geqslant2$, and at least two vertices of $D$ have neighbours on
$C$ by $2$-connectivity.
For each $x\in S$ choose an edge from $x$ to $D$.
If all chosen edges have the same end $v$ in $D$, take an edge $xw$
with $x\in S$ and $w\in V(D)\setminus\{v\}$ and replace $xv$ by $xw$.
Join the chosen ends in $D$ by a minimal subtree of $G[D]$.
Its leaves are among the chosen ends, so adding the $s$ chosen edges gives a tree
whose leaves are on $C$.
It has at least $s+1$ edges, whence $s+1\leqslant k-1$.
\end{proof}

\subsection{A reduction at a block}
For distinct $x,y\in S$, the graph $G[V(D)\cup\{x,y\}]+xy$ need not
be $2$-connected. We consider the block containing $xy$. The following
lemma is stated for a general connected set $U$ since we shall apply
it repeatedly.

\begin{lem}\label{block}
Let $U$ be a connected vertex set meeting $H$, with $A=N(U)$, $h=|A|\geqslant3$ and
$f=\operatorname{def}(U)\geqslant0$.
Suppose every tree with all leaves in $A$ and all internal vertices in $U$ has at
most $k-1$ edges.
Suppose that for some distinct $x,y\in A$ every $x$--$y$ path through
$U$ has length less than $k-h+1-f$. Then there exist a connected set
$T\subsetneq U$ meeting $H$ and a vertex $v\in U\setminus T$ such that
\begin{equation}\label{smaller}
 \begin{gathered}
  2\leqslant\operatorname{def}(T)\leqslant f+1,\qquad
  v\in N(T)\subseteq\{v\}\cup(A\setminus\{x,y\}),\\
  G[U\setminus T]\text{ is connected}.
 \end{gathered}
\end{equation}
\end{lem}
\begin{proof}
In $F=G[U\cup\{x,y\}]+xy$, the edge $xy$ lies on a cycle since
$G[U]$ is connected and both $x$ and $y$ have neighbours in $U$.
Let $K$ be the $2$-connected block containing $xy$ and put
$I=V(K)\setminus\{x,y\}$. Thus $I\ne\varnothing$.
Each component $T_i$ of $F-V(K)$ has a unique neighbour $v_i$ in $K$.
Indeed, a path through $T_i$ joining two distinct vertices of $K$
would enlarge this block.
Connectivity of $G[U]$ implies $v_i\in I$.
It follows that
\[
 v_i\in N(T_i)\subseteq\{v_i\}\cup(A\setminus\{x,y\}).
\]
Also $G[U\setminus T_i]$ is connected, since a path in $G[U]$ with
both ends outside $T_i$ cannot enter and leave $T_i$ through
the same vertex $v_i$.

We first show that $\operatorname{def}(T_i)\geqslant2$ whenever
$T_i$ meets $H$. By the fan lemma applied in $K$ (see~\cite{BM}),
there is an $x$--$y$ path through $v_i$ in $K$. This path avoids $xy$.
Since $T_i$ is a component of $G-(A\cup\{v_i\})$, Lemma~\ref{fan}
gives a fan with centre in $T_i$ and ends in $A\cup\{v_i\}$.
Neither $x$ nor $y$ is an end. If $v_i$ is an end, the path and
the fan meet only at $v_i$. Otherwise, join $v_i$ to the fan by
a shortest path in $G[T_i\cup\{v_i\}]$. In either case we obtain a
tree with leaves in $A$ and internal vertices in $U$. It contains
all the edges of the fan and at least two more. Hence
\[
 k-1\geqslant k-\max\{0,1+\operatorname{def}(T_i)\}+2,
\]
so $\operatorname{def}(T_i)\geqslant2$.
For $T_i$ disjoint from $H$ we have $\operatorname{def}(T_i)=|T_i|$.

Put $R=k-h+2$. Every high vertex of $U$ has degree at least $R$ in
$F$, since it can lose neighbours only in $A\setminus\{x,y\}$.
A longest $x$--$y$ path in $K$ has length at least two and therefore
avoids $xy$. By hypothesis its length is less than $R-f-1$.

We next show that some $T_i$ meets $H$. Suppose otherwise and put
$a=\sum_i|T_i|$. Then $U\cap H\subseteq I$ and $w(I)=a-f$. Since each
$T_i$ has a unique neighbour in $K$, the sum of the degree losses of
the high vertices in passing from $F$ to $K$ is at most $a$.
If $a\leqslant f+1$, designate all high vertices of $I$. Each has
degree at least $R-a$ in $K$, so Lemma~\ref{path} gives an $x$--$y$
path of length at least $(R-a)-\max\{0,f-a+1\}=R-f-1$, a contradiction.

Suppose $a\geqslant f+2$. Designate all high vertices of $I$ except
those that lose at least $f+2$ neighbours. If $b$ vertices are
excluded, then $a\geqslant b(f+2)$. The number of designated vertices
minus the number of undesignated vertices in $I$ is $a-f-2b$.
This is positive if $b=0$, and for $b\geqslant1$ we have
\[
 a-f-2b=\bigl(a-b(f+2)\bigr)+(b-1)f\geqslant0.
\]
As $I\ne\varnothing$, at least one vertex is designated. If the
difference is positive, the designated vertices have degree at least
$R-f-1$ in $K$, and Lemma~\ref{path} gives the required contradiction.
If the difference is zero, then $a=b(f+2)$, so the excluded vertices
alone lose $a$ neighbours in total. Thus every designated vertex
has degree at least $R$ in $K$. Lemma~\ref{path} now gives a path of
length at least $R-1$, again a contradiction.

Let $X$ be the set of high vertices in $I$ that lose at least two
neighbours in passing from $F$ to $K$. Put
$A_0=\sum_i\operatorname{def}(T_i)$ and $j=A_0-2|X|$.
For each $z\in X$, the components $T_i$ with $v_i=z$ have total
deficit at least two. Indeed, this holds if any of them meets $H$,
and otherwise their total deficit equals their total order, which
is at least two. Each component occurs in at most one such sum,
so $j\geqslant0$.

Designate the vertices in $(I\cap H)\setminus X$.
Since $-f=w(U)=w(I)-A_0$, their excess over the remaining vertices of $I$ is
$w(I)-2|X|=A_0-f-2|X|=j-f$.
If $j=0$, then $v_i\in X$ for every $i$, since each omitted
component has positive deficit.
The designated vertices then have degree at least $R$ in $K$.
If $j\geqslant1$, they have degree at least $R-1$.
If $(I\cap H)\setminus X$ is nonempty, Lemma~\ref{path} gives an
$x$--$y$ path in $K$ of length at least
\[
 \begin{cases}
 R-(f+1), & j=0,\\
 R-1-\max\{0,f-j+1\}, & j\geqslant1.
 \end{cases}
\]
Both expressions are at least $R-f-1$, contrary to our hypothesis.
Thus $(I\cap H)\setminus X=\varnothing$, and hence $I\cap H=X$.

Choose $T=T_i$ meeting $H$ and put $v=v_i$ and $b=|I\cap H|$.
For each high vertex of $I$ other than $v$, the components attached
to it have total deficit at least two and none of them is $T$. Thus
\[
 \operatorname{def}(T)=f+w(I)-\sum_{T_j\ne T}\operatorname{def}(T_j)
 \leqslant f+b-2\max\{0,b-1\}\leqslant f+1.
\]
Together with the first part of the proof this gives~\eqref{smaller}.
\end{proof}

\subsection{The deficits of the components of $G-C$}
\begin{lem}\label{positive}
Suppose $k\geqslant6$ and let $C$ be any longest cycle among those
meeting $L$. Then every component of $G-C$ has positive deficit.
\end{lem}
\begin{proof}
By~\eqref{total}, it suffices to rule out a component $D$ of deficit
zero. Such a component meets $H$.
By Lemma~\ref{tree}, we may apply Lemma~\ref{block} with $U=D$.
Since no set $T$ can satisfy $2\leqslant\operatorname{def}(T)\leqslant1$,
any two distinct vertices of $S$ are joined through $D$ by a path of
length at least $k-s+1$. Each gap therefore has adjusted length at least $k-s+1$.
Summing over all gaps and using~\eqref{size}, we obtain
\[
 2k-1\geqslant s(k-s+1)=3(k-2)+(s-3)(k-2-s)\geqslant3(k-2).
\]
This contradicts $k\geqslant6$.
\end{proof}

\begin{lem}\label{exchange}
Let $W$ be the set of internal vertices of a gap of $D$, and let $E=\sum_{D_i\ne
D}d_i$.
Suppose $C-W$ contains a low vertex and $w(W)>E$.
Then the actual length of the gap exceeds the length of every path through $D$
joining its ends.
\end{lem}
\begin{proof}
Replacing the gap by a longer path through $D$ would give a longer
cycle meeting $L$. Suppose that a path $Q$ through $D$ joining the ends
of the gap has the same length as the gap. Replacing the gap by $Q$ gives another
longest cycle $C'$ among those meeting $L$.

No vertex of $W$ belongs to $S$, so $W$ has no neighbour in $D$.
Since $W$ is nonempty and connected, the component of $G-C'$ containing
$W$ consists of $W$ and some components of $G-C$ other than $D$.
By~\eqref{total} its weight is at least $w(W)-E>0$, contrary
to~\eqref{total} applied to $C'$.
\end{proof}

We can now exclude $k=5$. In this case~\eqref{total} gives $q=1$,
$\eta=0$ and $d_i=0$ for all $i$. Let $D$ be a component of $G-C$
meeting $H$. By~\eqref{size}, $s=3$. As in the proof of
Lemma~\ref{positive}, each pair of attachments is joined through $D$
by a path of length at least three. The three gaps have total length
nine and hence each has length three. Since $q=1$, some gap has two
high internal vertices. Its interior has weight two and $E=0$,
contrary to Lemma~\ref{exchange}.

Henceforth $k\geqslant6$. Among the components of $G-C$ meeting $H$,
choose $D$ of minimum deficit. Put
\[
 S=N_C(D),\qquad s=|S|,\qquad d=\operatorname{def}(D)\geqslant1,\qquad E=\sum_{D_i\ne D}d_i.
\]
In particular, $\eta+2q+d+E\leqslant k-3$.

\subsection{A partition of $N_C(D)$}

\begin{lem}\label{partition}
\postdisplaypenalty=10000\relax
There is a partition $\{S_1,\ldots,S_g\}$ of $S$ into $g\geqslant3$
nonempty parts such that whenever $x\in S_i$ and $y\in S_j$ with
$i\ne j$, there is an $x$--$y$ path through $D$ of length at least
\[
 p_0+\epsilon_i+\epsilon_j,\qquad p_0=k-s+1-d,
\]
where $\epsilon_i=1$ if $|S_i|\geqslant2$ and $\epsilon_i=0$ otherwise.
\end{lem}
\begin{proof}
We apply Lemma~\ref{block} successively, starting with $U=D$.
At each step $U$ is a connected subset of $D$ meeting $H$. Write
$A=N(U)$, $h=|A|$ and $f=\operatorname{def}(U)$. To each $a\in A$
we associate a tree $J_a$ rooted at $a$ so that the following
conditions hold.
\begin{enumerate}
\setlength{\itemsep}{4pt}\setlength{\parsep}{0pt}
\item[(1)] The trees are pairwise vertex-disjoint and lie in
$(D\setminus U)\cup S$.
The sets $V(J_a)\cap S$ partition $S$ into nonempty parts.
\item[(2)] If $a\in V(C)$, then $J_a$ consists of $a$ alone. Otherwise,
every vertex of $J_a$ on $C$ is a leaf.
\item[(3)] $h+f\leqslant s+d$.
\end{enumerate}
Initially $A=S$ and each $J_a$ consists of $a$ alone.
Since $U$ is a component of $G-A$ and $C$ contains at least $k+2$
high vertices, $2$-connectivity and Lemma~\ref{cut} imply $h\geqslant3$.

Let $T_0$ be a tree with leaves in $A$ and internal vertices in $U$.
For each leaf $a$, extend $T_0$ along a path in $J_a$ from $a$ to
a vertex of $S$. By (1) and (2), the paths are disjoint, avoid $U$
and have no internal vertices on $C$. The resulting tree has all
leaves on $C$ and all internal vertices in $D$, so
$|E(T_0)|\leqslant k-1$ by Lemma~\ref{tree}. In particular $f\geqslant0$,
since otherwise Lemma~\ref{fan} would give such a tree $T_0$ with at
least $k$ edges.

If every two distinct vertices of $A$ are joined through $U$ by a
path of length at least $k-h+1-f$, we stop. Otherwise choose $x,y\in A$
for which no such path exists. Let $T,v$ be as in Lemma~\ref{block}
and put $A'=N(T)$. By~\eqref{smaller},
\[
 |A'|\leqslant h-1,\qquad \operatorname{def}(T)\leqslant f+1,\qquad |A'|+\operatorname{def}(T)\leqslant h+f.
\]
For $a\in A'\setminus\{v\}$ retain $J_a$. For each $a\in A\setminus A'$,
choose a neighbour $u_a\in U\setminus T$, which exists since
$a\in N(U)\setminus N(T)$. As $G[U\setminus T]$ is connected, it
contains a tree spanning $v$ and all the vertices $u_a$. This tree
is disjoint from the $J_a$. Adding the edges $au_a$ and the trees
$J_a$ for $a\in A\setminus A'$ gives a tree $J_v$ rooted at $v$.
Every root on $C$ added in this way becomes a leaf. The new part
$V(J_v)\cap S$ is the union of the parts indexed by $A\setminus A'$,
including those of $x$ and $y$. Thus (1)--(3) hold with $T$ in place
of $U$.

Since $|A'|<|A|$, the process terminates. Write the final set $A$ as
$\{a_1,\ldots,a_g\}$ and put $S_i=V(J_{a_i})\cap S$. We have
$g\geqslant3$. For $i\ne j$, there is an $a_i$--$a_j$ path through
$U$ of length at least $k-h+1-f\geqslant p_0$ by (3). Extend this
path to $x\in S_i$ and $y\in S_j$ along $J_{a_i}$ and $J_{a_j}$,
respectively. By (1) and (2), the resulting path is simple and all
its internal vertices lie in $D$. If $|S_i|\geqslant2$, then
$a_i\notin V(C)$, so the extension at $a_i$ adds at least one edge.
The same holds at $a_j$ if $|S_j|\geqslant2$.
\end{proof}

\section{Proof of Theorem~\ref{main}}\label{finish}
Let $S_1,\ldots,S_g$ be the parts of $S=N_C(D)$ given by
Lemma~\ref{partition}. We retain the notation of Section~\ref{structure}.

\subsection{Choosing high vertices on the cycle}\label{succ}
For an orientation of $C$, write $x^+$ for the successor of $x$ and
$S^+=\{x^+:x\in S\}$. Choose the orientation that minimises
$n_0=|S^+\cap L|$.

For distinct $x,y\in S$, delete $xx^+$ and $yy^+$ from $C$ and join
$x$ to $y$ by a path through $D$. The resulting $x^+$--$y^+$ path
contains all vertices of $C$ and at least one vertex of $D$. A cycle
on this vertex set would be longer than $C$ and would meet $L$.
The two remaining segments of $C$ form the initial and terminal
segments of the path. Hence Lemma~\ref{endcount} with $Z=V(C)$ gives
\[
 d_C(x^+)+d_C(y^+)\leqslant m.
\]
Since each gap has length at least two, $S^+\cap S=\varnothing$.
If two successors had neighbours in the same component of $G-C$, this
component would differ from $D$. A path through it joining the two
successors would complete a longer cycle meeting $L$.

As $2k>m$, at most one high vertex of $S^+$ has all its neighbours
on $C$. Hence at least $s-n_0-1$ distinct components of $G-C$ other
than $D$ have neighbours in $S^+$. Thus $s-n_0\leqslant t$, and
$E\geqslant t-1$ by Lemma~\ref{positive}. Since $n_0\leqslant q$,
we obtain from~\eqref{total}
\begin{equation}\label{tau}
 \begin{gathered}
  s\leqslant q+t,\qquad E\geqslant t-1,\\
  \tau:=p_0-1-\eta=k-s-d-\eta\geqslant2q+E+3-s\geqslant q+2.
 \end{gathered}
\end{equation}

We call a gap a \emph{transition} if its ends lie in distinct parts
of $S$. Its actual length is at least $p_0-\eta=\tau+1$ by
Lemma~\ref{partition}. Since each $S_i$ is a proper nonempty subset
of $S$, at least one transition starts in $S_i$.

For each $i$, put $S_i^+=\{x^+:x\in S_i\}$. If $S_i^+\cap H\ne\varnothing$,
put $Y_i=S_i^+\cap H$. Otherwise choose a transition starting in $S_i$
and let $Y_i$ consist of its first high internal vertex. Such a vertex
exists since the transition has at least $\tau>q$ internal vertices.

Put $Y=\bigcup_{i=1}^gY_i$. The vertices of $Y$ lie in the interiors
of distinct gaps. Thus the $Y_i$ are pairwise disjoint and
$Y\cap S=\varnothing$. If $a$ is the number of indices $i$ for which
$S_i^+\cap H=\varnothing$, then $N:=|Y|=s-n_0+a$.

For $u\in Y_i$, let $x\in S_i$ be the initial vertex of the gap
containing $u$. We call $x$ the \emph{origin} of $u$. Denote by $b_u$
the number of vertices strictly between $x$ and $u$ on this gap.
All these vertices are low. For $u\in Y_i$ and $v\in Y_{i'}$ with
$i\ne i'$, put $j=b_u+b_v$ and $b=\max\{b_u,b_v\}$. We claim that
\begin{equation}\label{skip}
 n_0+j+b<2q+a.
\end{equation}
Let $\lambda$ be the number of nonzero terms among $b_u,b_v$.
The two sets of intervening vertices are disjoint, so $j\leqslant q$.
Each nonempty set contains exactly one vertex of $S^+\cap L$, namely
its first vertex. Counting their union with $S^+\cap L$ gives
$n_0+j-\lambda\leqslant q$. Also $\lambda\leqslant a$, since a positive
term can occur only for a part with no high successor.

We have $b<q$. Otherwise all $q$ low vertices of $C$ would occur
consecutively at the start of a single transition, immediately after
its initial vertex. Since the transition has at least $q+2$ internal
vertices, none of these low vertices immediately precedes a vertex of
$S$. Reversing the orientation would therefore reduce $n_0$ to zero,
contrary to its minimality. Hence
\[
 n_0+j+b\leqslant(q+\lambda)+(q-1)\leqslant2q+a-1.
\]

\subsection{A common interval of non-neighbours}
Let $u\in Y_i$ and $v\in Y_{i'}$ with $i\ne i'$, and let $x,y$ be
their respective origins. Write $C[p,z]$ for the directed segment
of $C$ from $p$ to $z$, including both ends. By Lemma~\ref{partition},
there is a $y$--$x$ path $Q$ through $D$ of length at least $p_0$.
The segments $C[u,y]$ and $C[v,x]$ are disjoint and together contain
$m-j$ vertices. Following $C[u,y]$, then $Q$, and finally $C[v,x]$
in reverse gives a $u$--$v$ path with at least
\[
 m-j+p_0-1=M+\tau-j>M
\]
vertices, since $j\leqslant q$ and $\tau\geqslant q+2$. No cycle
has this vertex set. Moreover, $u$ and $v$ cannot have neighbours
in a common component of $G-C$. Such a component would differ from
$D$, since $u,v\notin S$, and a path through it would complete a
cycle of length greater than $M$.

Two distinct vertices in the same $Y_i$ both belong to $S^+$, so
the same conclusion holds by Section~\ref{succ}. Thus
\begin{equation}\label{one-per-component}
 |N_C(U)\cap Y|\leqslant1
 \qquad\text{for every component $U$ of $G-C$.}
\end{equation}

\begin{figure}[htbp]
\centering\small
\setlength{\unitlength}{1mm}
\begin{picture}(128,40)
\thicklines
\put(15,29){\vector(1,0){12}}
\put(27,29){\line(1,0){74}}
\put(101,29){\vector(1,0){6}}
\put(107,29){\line(1,0){6}}
\put(113,5){\vector(-1,0){49}}
\put(64,5){\line(-1,0){49}}
\qbezier[26](15,5)(0,17)(15,29)
\qbezier[26](113,5)(128,17)(113,29)
\put(5,17){\makebox(0,0)[r]{$b_u$}}
\put(123,17){\makebox(0,0)[l]{$b_v$}}
\qbezier(15,5)(32,17)(64,17)
\qbezier(64,17)(96,17)(113,29)
\put(64,12){\makebox(0,0){\small path through $D$}}
\put(15,29){\circle*{1.6}}
\put(15,32){\makebox(0,0)[b]{$u$}}
\put(113,29){\circle*{1.6}}
\put(113,32){\makebox(0,0)[b]{$y$}}
\put(15,5){\circle*{1.6}}
\put(15,3){\makebox(0,0)[t]{$x$}}
\put(113,5){\circle*{1.6}}
\put(113,3){\makebox(0,0)[t]{$v$}}
\put(37,29){\circle*{1.6}}
\put(37,32){\makebox(0,0)[b]{$z$}}
\multiput(46,29)(6,0){7}{\circle{2}}
\put(46,32){\line(1,0){36}}
\put(46,32){\line(0,-1){1}}
\put(82,32){\line(0,-1){1}}
\put(64,34){\makebox(0,0)[b]{\small $r$ consecutive vertices}}
\end{picture}
\caption{The dotted arcs have $b_u$ and $b_v$ internal vertices,
respectively. The vertices $x,y,z$ lie in distinct parts of $S$.
The $r$ vertices following $z$ are shown on $C[u,y]$.}
\label{fig:interval}
\end{figure}
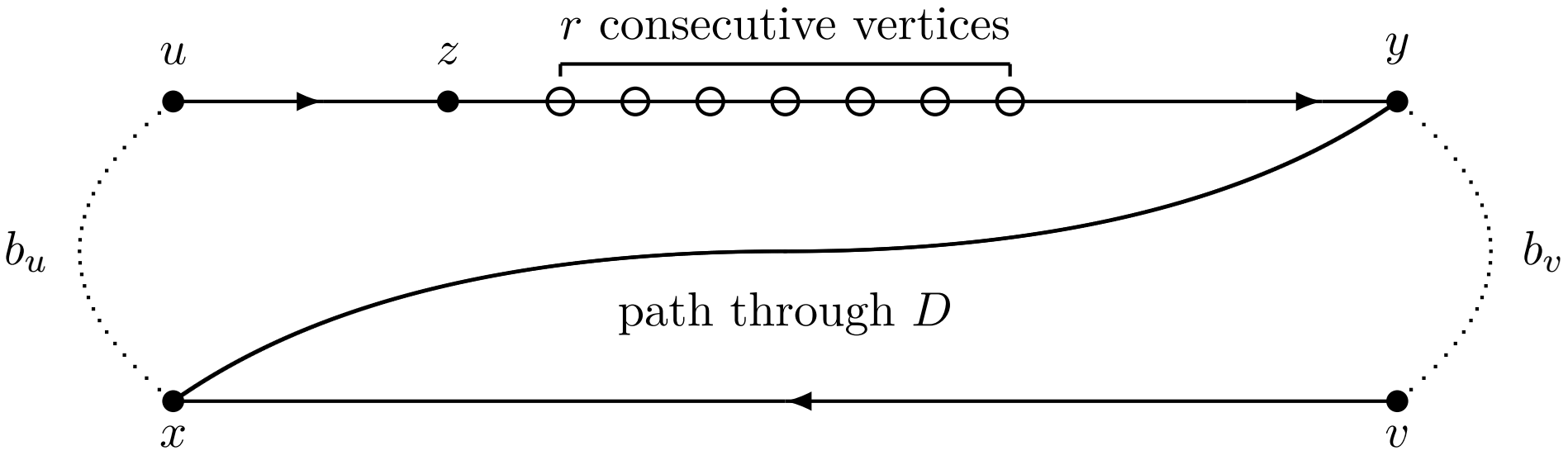

\begin{lem}\label{outside}
Let $u\in Y_i$ and $v\in Y_{i'}$, where $i\ne i'$.
Then at least one of $u,v$ has a neighbour in a component of $G-C$
containing a high vertex.
\end{lem}
\begin{proof}
Let $x,y$ be the origins of $u,v$, respectively. Since $g\geqslant3$,
we can choose a transition starting at a vertex $z$ in a third part.
Let $r=\tau-b$ and let $w_1,\ldots,w_r$ be the first $r$ vertices
after $z$ on $C$. They are internal to this transition.

None of the $w_\ell$ is adjacent to $u$ or $v$. Indeed, the construction
above applies to any two internal vertices of gaps starting in distinct
parts. Applied to $w_\ell$ and $u$, with initial vertices $z$ and $x$,
it omits only $(\ell-1)+b_u\leqslant r-1+b=\tau-1$ vertices of $C$.
The resulting path has at least $M+1$ vertices, so $w_\ell u\notin E(G)$.
Similarly, $w_\ell v\notin E(G)$.

Let $Z=V(C[u,y])\cup V(C[v,x])$. Since $z$ starts a gap distinct
from those starting at $x$ and $y$, the vertices $w_1,\ldots,w_r$
occur consecutively on one of these two segments
(Figure~\ref{fig:interval}). Lemma~\ref{endcount} gives
$d_Z(u)+d_Z(v)\leqslant |Z|-(r-1)$. The $j$ vertices of $C$ outside
$Z$ contribute at most $2j$ to the degree sum. Since $|Z|=m-j$,
$m=2k-1-\eta$ and $d_G(u)+d_G(v)\geqslant2k$, we obtain
\begin{equation}\label{degree}
\begin{aligned}
 d_C(u)+d_C(v)&\leqslant m-j-(r-1)+2j,\\
 d_{G-C}(u)+d_{G-C}(v)&\geqslant\eta+r-j=\eta+\tau-b-j.
\end{aligned}
\end{equation}

We claim that at most one vertex of $Y$ has no neighbour outside $C$.
For pairs in $S^+$ this follows from Section~\ref{succ}. Every other
pair belongs to distinct sets $Y_i,Y_{i'}$, so~\eqref{degree} applies.
Since $E\geqslant s-n_0-1$, we have $\tau\geqslant2q+2-n_0$
by~\eqref{tau}. The proof of~\eqref{skip} gives
$n_0+j\leqslant q+\lambda\leqslant q+2$ and $b\leqslant q-1$. Thus
\[
 \tau-b-j\geqslant2q+2-(n_0+j)-b
 \geqslant2q+2-(q+2)-(q-1)=1.
\]
The claim follows from~\eqref{degree}.

Let $\mathcal U$ consist of the components of $G-C$ containing a
neighbour of $u$ or $v$. Suppose none of them meets $H$. Then
$\operatorname{def}(U)=|U|$ for every $U\in\mathcal U$. Since
$Y\cap S=\varnothing$, no vertex of $Y$ has a neighbour in $D$.
By the claim, at least $N-3$ vertices of $Y\setminus\{u,v\}$ have
neighbours outside $C$. By~\eqref{one-per-component}, these neighbours
lie in distinct components outside $\mathcal U$, each of deficit at
least one by Lemma~\ref{positive}. Thus the components in $\mathcal U$
have total deficit at most $E-(N-3)$. As no component contains
neighbours of both $u$ and $v$,
\[
 d_{G-C}(u)+d_{G-C}(v)
 \leqslant\sum_{U\in\mathcal{U}}|U|
 =\sum_{U\in\mathcal{U}}\operatorname{def}(U)\leqslant E-N+3.
\]
On the other hand, \eqref{degree}, \eqref{tau} and~\eqref{skip} give
\[
 \eta+\tau-b-j\geqslant 2q+E+3-s-b-j
 > E+3-s+n_0-a=E-N+3.
\]
This is a contradiction.
\end{proof}

\subsection{Lengths of the gaps}
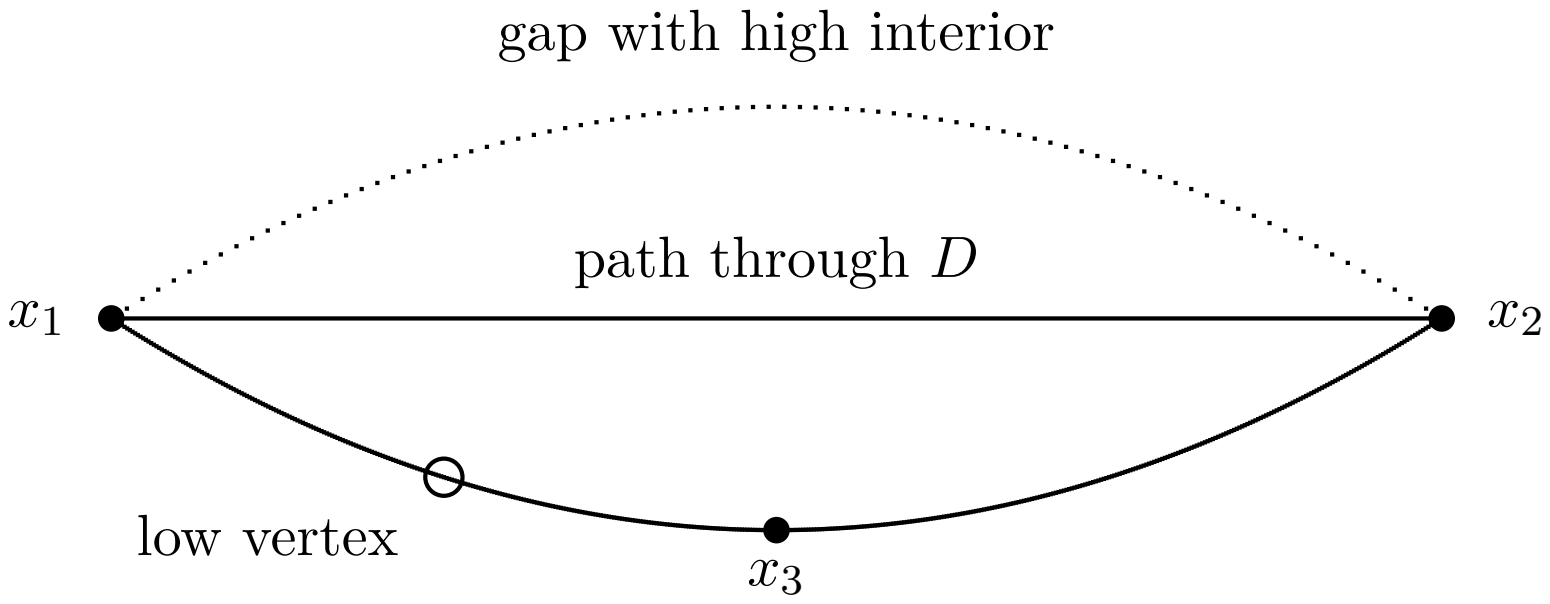
\begin{figure}[htbp]
\centering\small
\setlength{\unitlength}{1mm}
\begin{picture}(120,42)
\thicklines
\qbezier[85](16,20)(60,48)(104,20)
\put(60,37){\makebox(0,0)[b]{\small gap with high interior}}
\put(16,20){\line(1,0){88}}
\put(60,22){\makebox(0,0)[b]{\small path through $D$}}
\qbezier(16,20)(60,-8)(104,20)
\put(16,20){\circle*{1.6}}
\put(13,20){\makebox(0,0)[r]{$x_1$}}
\put(104,20){\circle*{1.6}}
\put(107,20){\makebox(0,0)[l]{$x_2$}}
\put(60,6){\circle*{1.6}}
\put(60,4){\makebox(0,0)[t]{$x_3$}}
\put(38,9.5){\circle{2.4}}
\put(35,7){\makebox(0,0)[tr]{\small low vertex}}
\end{picture}
\caption{The dotted arc and the $x_1$--$x_2$ path through $D$ both
have length $2d+3$. The low vertex may also belong to $S$.}
\label{fig:exchange}
\end{figure}

\begin{proof}[Proof of Theorem~\ref{main}]
Choose $u_i\in Y_i$ for $1\leqslant i\leqslant g$. By
Lemma~\ref{outside}, at least $g-1$ of these vertices have a
neighbour in a component of $G-C$ meeting $H$. These components
are distinct by~\eqref{one-per-component}, and none is $D$. Each
has deficit at least $d$ by the choice of $D$, while all other
components have deficit at least one by Lemma~\ref{positive}. Hence
\begin{equation}\label{many}
 E\geqslant(g-1)d,\qquad E\geqslant t-1+(g-1)(d-1).
\end{equation}
Put $R=k-s$. Using $s\leqslant q+t$, $\eta\geqslant0$ and
$q\geqslant1$ in~\eqref{total} and~\eqref{many}, we obtain
\begin{equation}\label{lower}
\begin{aligned}
 R&\geqslant3+\eta+2q+d+E-s\\
  &\geqslant2+\eta+q+d+(g-1)(d-1)\geqslant g(d-1)+4.
\end{aligned}
\end{equation}

At least one transition starts in each part $S_i$. Each transition
has adjusted length at least $p_0=R+1-d$, and every other gap has
length at least two. By~\eqref{lower},
$p_0-2=R-d-1\geqslant(g-1)(d-1)+2>0$.

If $s>g$, some part $S_i$ has at least two vertices. One transition
starts in $S_i$ and another ends in $S_i$. By Lemma~\ref{partition},
both have adjusted length at least $p_0+1$. Put $\epsilon=2$ if
$s>g$ and $\epsilon=0$ otherwise. Summing the adjusted lengths of the
$s$ gaps and substituting $k=R+s$, we obtain
\[
 2k-1\geqslant 2s+g(R-d-1)+\epsilon,\qquad
 (g-2)R\leqslant g(d+1)-1-\epsilon.
\]
If $g\geqslant4$, this contradicts~\eqref{lower}, since
\[
 (g-2)\bigl(g(d-1)+4\bigr)-g(d+1)
 =g(g-3)(d-1)+2(g-4)\geqslant0.
\]
For $g=3$ we obtain $3d+1\leqslant R\leqslant3d+2-\epsilon$.
Hence $\epsilon=0$ and $s=g=3$.
Now $E\geqslant2d$ by~\eqref{many}, so
\[
 3d+5\leqslant3+\eta+2q+d+E\leqslant k=R+3\leqslant3d+5.
\]
Equality holds throughout, so $k=3d+5$, $\eta=0$, $q=1$ and $E=2d$.
All three gaps are transitions. Since $\eta=0$ and $3p_0=2k-1$,
each gap has length $p_0=2d+3$. Choose a gap whose interior $W$
does not contain the unique low vertex of $C$ (Figure~\ref{fig:exchange}).
Then $w(W)=2d+2>E$ and $C-W$ meets $L$. By Lemma~\ref{exchange},
every path through $D$ joining the ends of this gap has length less
than $p_0$, contrary to Lemma~\ref{partition}.
\end{proof}

\clearpage
\section*{Declaration on the use of generative AI}

We used ChatGPT to help develop and refine the proofs, check the
arguments and calculations, and revise the exposition.

\section*{Acknowledgements}

We are grateful to Professor Hao Li for bringing the
H\"aggkvist--Jackson conjecture to our attention in 2023
and inspiring our interest in this problem.

\begingroup
\linespread{1.02}
\endgroup
\end{document}